# Dynamics of composition operators on Banach space of measurable functions

JunHyok Choe, HyonHui Ju*

Faculty of Mathematics, **Kim Il Sung** University,
Pyongyang, Democratic People’s Republic of Korea

ABSTRACT. In this paper, we study transitivity and disjoint transitivity via a Furstenberg family $\mathcal{F}$ for composition operators defined on Banach space of measurable functions. We first characterize the $\mathcal{F}-$transitivity for composition operators on this space. Next we prove some equivalences between $\mathcal{F}-$ versions of recurrence, hypercyclicity and transitivity in the dissipative context. We also characterize the disjoint $\mathcal{F}-$transitivity for a tuple of composition operators and show that disjoint hypercyclicity and Disjoint Hypercyclicity Criterion are equivalent under certain conditions, which is not usually the case. We apply our results to characterize $\mathcal{F}-$transitive and disjoint $\mathcal{F}-$ transitive composition operators on Orlicz-Lorentz spaces. Finally, we give an example of a tuple of weighted pseudo-shifts on $l^p(\mathbb{Z})$ such that both the tuple and its inverses satisfy the Disjoint Hypercyclicity Criterion.

## 1. INTRODUCTION

Linear Dynamics, which is the study on the dynamical behavior of linear operators, has been the focus of intensive research for the last few decades. Many authors developed and investigated various dynamical properties such as hypercyclicity, frequent hypercyclicity, topological transitivity, topological mixing and chaos etc. Such notions represent specific aspects of the dynamical behavior of the operator, and the relations between them have been the central problem of the theory.

A good tool for distinguishing several dynamical properties is a weighted shift. Due to their simple structure, weighted shifts make it convenient to find many separating examples. However, there are some cases in which they fail. For example, we cannot construct a weighted shift that is chaotic and frequently hypercyclic but not topologically mixing. Recently, F. Bayart and E. Matheron showed that such an example can be easily constructed by using composition operators (Example 5.20 [8]).

*Corresponding author E-mail address: hh.ju0524@ryongnamsan.edu.kp (HyonHui Ju)

In this paper, we study dynamics of a composition operator $T_f: \varphi \mapsto \varphi \circ f$, which includes weighted shifts as an example. Dynamical properties of composition operators have been studied extensively in many papers, see e.g. [1, 4, 5, 8, 18, 20]. In particular, [5] characterized topological transitivity and mixing of composition operators in the general context which contain Lebesgue spaces as a special case. In [20] the authors further generalized this setting and showed that topological transitivity is equivalent to weak mixing in their framework, where they also exhibited a mixing composition operator which does not satisfy the Kitai’s Criterion. Moreover, the recent paper [8] continued this work by characterizing supercyclicity and other important notions for composition operators in the same context.

On the other hand, [6, 9, 12, 14] generalized some well-known dynamical notions by using Furstenberg families. For instance, in [9] the authors introduced the concept of $\mathcal{F}-$transitivity to classify topological transitivity, and redescribed topological mixing, ergodicity and weak mixing by using $\mathcal{F}-$transitivity. Based on this work, [1] generalized the previous result on "mild" transitivity of a composition operator on the space of holomorphic functions by characterizing its $\mathcal{F}-$transitivity.

In the present paper, we also study disjoint dynamics of composition operators. The disjointness in Linear Dynamics was first introduced in [2, 3] and investigated in numerous papers [11, 13, 14, 16, 22, 27, 28, 29, 30, 31]. Disjoint hypercyclicity for weighted pseudo-shifts on $l^p(\mathbb{Z})$ was characterized in [13] while several disjoint dynamical properties for composition operators were investigated in [22, 31]. In particular, the disjoint $\mathcal{F}-$transitivity for composition operators on the space of holomorphic functions was characterized in [22].

The main aim of this paper is as follows: First, we generalize the results of [20] on topological transitivity and mixing by characterizing $\mathcal{F}-$transitivity for composition operators in the same framework. We also prove some equivalences between $\mathcal{F}-$ versions of recurrence, transitivity and hypercyclicity in the dissipative context.

Next, we study disjoint dynamics for a tuple of composition operators. We give a characterization of disjoint $\mathcal{F}-$transitivity and show that for certain cases, disjoint hypercyclicity implies Disjoint Hypercyclicity Criterion, which is never valid in general. We also state some conditions for disjoint chaos of composition operators on $L^p$.

Finally, we give some applications of our results. We show that the Orlicz-Lorentz space, which is a generalization of Lebesgue space, is a concrete example of our framework and apply our results to study dynamics of composition operators on this space. Another application is an enhancement of the result in [27], that is, we construct a tuple of invertible weighted pseudo-shifts on $l^p(\mathbb{Z})$ such that both the tuple and its inverses satisfy the Disjoint Hypercyclicity Criterion.

# 2. PRELIMINARIES

## 2.1. Linear dynamics and Furstenberg families

First we recall the notion of the Furstenberg family(see [6, 9, 12] for more details).

Let $\mathcal{P}$ be a collection of all subsets of $\mathbb{N}$. $\mathcal{F} \subset \mathcal{P}$ is called a *Furstenberg family*(or *family* in short) if it is hereditarily upward(i.e. $F_1 \subset F_2$ and $F_1 \in \mathcal{F}$ imply $F_2 \in \mathcal{F}$).

A Furstenberg family $\mathcal{F}$ is said to be *proper* if it is a nonempty proper subset of $\mathcal{P}$.

All the families considered in this paper are assumed to be proper and only contain infinite sets.

$\mathcal{F}$ is said to be *left-invariant* if for any $i \in \mathbb{N}$ and $A \in \mathcal{F}$, we have $(A - i) \cap \mathbb{N} \in \mathbb{F}$. We say $\mathcal{F}$ is *right-invariant* if for any $i \in \mathbb{N}$ and $A \in \mathcal{F}$, $A + i \in \mathcal{F}$. When $\mathcal{F}$ is both left-invariant and right-invariant, $\mathcal{F}$ is said to be *tranlation-invariant*.

One can also gain translation-invariance by reducing a family. Given a Furstenberg family $\mathcal{F}$, we define

$$\widetilde{\mathcal{F}_+} = \{A \in \mathbb{N}: \forall N \in \mathbb{Z}_+, \exists B \in \mathcal{F}, A \supset B + [0,N]\},$$

$$\widetilde{\mathcal{F}_-} = \{A \in \mathbb{N}: \forall N \in \mathbb{Z}_+, \exists B \in \mathcal{F}, A \supset (B + [-N,0]) \cap \mathrm{N}\},$$

$$\widetilde{\mathcal{F}} = \{A \in N: \forall N \in \mathbb{Z}_+, \exists B \in F, A \supset (B + [-N,N]) \cap N\}.$$

One can check that the following inclusions hold:

$$\widetilde{\mathcal{F}} \subset \widetilde{\mathcal{F}_+} \subset \mathcal{F}, \quad \widetilde{\mathcal{F}} \subset \widetilde{\mathcal{F}_-} \subset \mathcal{F}$$

and that $\widetilde{\mathcal{F}_-}$ is right-invariant, $\widetilde{\mathcal{F}_+}$ is left-invariant and $\widetilde{\mathcal{F}}$ is translation-invariant.

For a subset $S \subset \mathbb{N}$, its lower density is defined as

$$\underline{d}(S) = \liminf_{N \to \infty} \frac{\mathrm{card}\{n \in S: n \le N\}}{N}$$

and lower Banach density as

$$\underline{Bd}(S) = \lim_{N \to \infty} \inf_{m > 0} \frac{\mathrm{card}\{n \in S: m < n \le m + N\}}{N},$$

where upper density $\overline{\mathrm{d}}(S)$ and upper Banach density $\overline{\mathrm{Bd}}(S)$ are defined to be corresponding upper limits, respectively.

Some examples of Furstenberg families are the following:

- the family $\mathcal{F}_{\mathrm{inf}}$ of all infinite subsets of $\mathbb{N}$;
- the family $\mathcal{F}_{\mathrm{cof}}$ of cofinite sets(i.e. sets of which complements are finite);

- the family $\mathcal{F}_{\mathrm{t}}$ of *thick* sets(i.e. sets containing arbitrarily long intervals);
- the family $\mathcal{F}_{\mathrm{s}}$ of *syndetic* sets(i.e. sets of which all "gaps" are bounded);
- the family $\underline{\mathcal{D}}$ of sets with positive lower density;
- the family $\overline{\mathcal{D}}$ of sets with positive upper density;
- the family $\overline{\mathcal{B}D}$ of sets with positive upper Banach density;
- the family $\mathcal{AP}_{\mathrm{b}}$ of sets with arbitrarily long arithmetic progressions with bounded step.

One can easily see that all the families mentioned above are translation-invariant. Given a family $\mathcal{F}$, the block family $b\mathcal{F}$ is defined by

$$bF = \{A \subset N : \exists B \in F, \forall F \subset B(\text{finite}), \exists n \in N, F + n \subset A\}.$$

Then $\mathcal{F} \subset b\mathcal{F}$ and $bb\mathcal{F} = b\mathcal{F}$. One can check that $\mathcal{F}_{\mathrm{inf}}$, $\mathcal{F}_{\mathrm{t}}$, $\overline{\mathcal{BD}}$ and $\mathcal{AP}_{\mathrm{b}}$ are block families.

Next we recall some well-known dynamical properties of operators.

Let $\mathcal{X}$ be a topological vector space and $T$ be a continuous linear map on $\mathcal{X}$. For any nonempty open sets $U$ and $V$ of $\mathcal{X}$, the *return set* from $U$ to $V$ is defined by

$$N(U,V) = \{n \in N : T^n(U) \cap V \neq \emptyset\}.$$

$T$ is said to be *topologically mixing(ergodic, weakly mixing, transitive* resp.) on $\mathcal{X}$ if for any nonempty open sets $U$ and $V$ of $\mathcal{X}$, $N(U,V) \in \mathcal{F}_{\mathrm{cof}}(\mathcal{F}_{\mathrm{s}}, \mathcal{F}_{\mathrm{t}}, \mathcal{F}_{\mathrm{inf}}$ resp.).

$T$ is called $\mathcal{F}-$*transitive* if $N(U,V) \in \mathcal{F}$ for any nonempty open sets $U$ and $V$. By definition, we see that $\mathcal{F}_{\mathrm{inf}}-$ transitivity coincides with topological transitivity, while $\mathcal{F}_{\mathrm{cof}}-$ transitivity coincides with topological mixing, $\mathcal{F}_{\mathrm{t}}-$transitivity with weak mixing and $\mathcal{F}_{\mathrm{s}}-$transitivity with ergodicity. $T$ is topologically $\mathcal{F}-$*recurrent* if $N(U,U) \in \mathcal{F}$ for any nonempty open set $U \subset \mathcal{X}$.

$T$ is called $\mathcal{F}-$*hypercyclic* if there exists some $x \in \mathcal{X}$ such that for any nonempty open set $U \subset \mathcal{X}$, $N(x,U) := \{n \in \mathbb{N} : T^n x \in U\} \in \mathcal{F}$.

A vector $x \in \mathcal{X}$ is called an $\mathcal{F}-$ *recurrent vector* for $T$ if for every neighborhood $U$ of $x$, $N(x,U) \in \mathcal{F}$. If the set of $\mathcal{F}$-recurrent vectors is dense in $\mathcal{X}$, then $T$ is called $\mathcal{F}-$*recurrent* on $\mathcal{X}$.

For a tuple of $N \geq 2$ operators, the concepts of disjoint hypercyclicity, transitivity and chaos are defined as follows.

$(T_1, \ldots, T_N)$ is said to be *disjoint hypercyclic*(in short, $d-$*hypercyclic*) on $\mathcal{X}$ if the direct sum $T_1 \oplus \ldots \oplus T_N$ has a hypercyclic vector of the form $(x, \ldots, x)$ in $\mathcal{X}^N$. $(T_1, \ldots, T_N)$ is *disjoint weakly mixing* if $(T_1 \oplus T_1, \ldots, T_N \oplus T_N)$ is disjoint hypercyclic on $\mathcal{X} \oplus \mathcal{X}$.

A tool to show that the operators are disjoint hypercyclic is the Disjoint Hypercyclicity Criterion defined in [3]. We say that $(T_1, \ldots, T_N)$ satisfies the *Disjoint Hypercyclicity Criterion* if there exist a strictly increasing sequence $(n_k)_{k=1}^{\infty}$ of positive integers, dense subsets $\mathcal{X}_0, \mathcal{X}_1, \ldots, \mathcal{X}_N$ of $\mathcal{X}$ and mappings

$S_{r,k}: \mathcal{X}_r \to \mathcal{X} (1 \leq r \leq N, k \in \mathbb{N})$ such that

$$T_r^{n_k} \to 0 \text{ pointwise on } \mathcal{X}_0,$$

$$S_{r,k} \to 0 \text{ pointwise on } \mathcal{X}_r,$$

$$(T_r^{n_k} S_{s,k} - \delta_{r,s} Id_{\mathcal{X}_r}) \to 0 \text{ pointwise on } \mathcal{X}_r (1 \leq s \leq N).$$

as $k \to \infty$.

$(T_1, \ldots, T_N)$ is called *disjoint topologically transitive* (in short, $d-$*topologically transitive*) if for any nonempty open sets $U, V_1, \ldots, V_N \subset \mathcal{X}$, the *disjoint return set*

$$N(U, V_1, \ldots, V_N) := \{n \in N : U \cap \bigcap_{r=1}^{N} T_r^{-n}(V_r) \neq \emptyset\}$$

is nonempty. $(T_1, \ldots, T_N)$ is called *disjoint mixing* if $N(U, V_1, \ldots, V_N)$ is cofinite for every $U, V_1, \ldots, V_N \subset \mathcal{X}$.

More generally, $(T_1, \ldots, T_N)$ is said to be *disjoint* $\mathcal{F}-$ *transitive* if $N(U, V_1, \ldots, V_N) \in \mathcal{F}$ for any nonempty open sets $U, V_1, \ldots, V_N \subset \mathcal{X}$.

$(T_1, \ldots, T_N)$ is called *disjoint chaotic* if it is disjoint transitive and the set of periodic vectors

$$\{(x_1, \ldots, x_N) \in \mathcal{X}^N : \exists n \in N, (T_1^n x_1, \ldots, T_N^n x_N) = (x_1, \ldots, x_N)\}$$

is dense in $\mathcal{X}^N$.

For more details on dynamical properties of linear operators, see [7, 16, 21].

## 2.2. Orlicz-Lorentz spaces

In this subsection, we state the notion and collect some basic properties of Orlicz-Lorentz spaces (see [15, 23, 24, 25] for more details).

Let $(X, \mathcal{B}, \mu)$ be a $\sigma$-finite measure space and $\varphi$ be a complex-valued measurable function on $X$. For $s \geq 0$, the *distribution function* of $\varphi$ is defined by

$$\mu_\varphi(s) = \mu\{x \in X : |\varphi(x)| > s\}.$$

And the *decreasing rearrangement* of $\varphi$ is given by

$$\varphi^*(t) = inf\{s > 0 : \mu_\varphi(s) \leq t\} \quad (t \geq 0).$$

A non-increasing and locally integrable function $v: I \to (0, \infty)$ is called a *weight function*, where $I = [0, \mu(X)]$ if $\mu(X) < \infty$ and $I = [0, \infty)$ if $\mu(X) = \infty$. In order to avoid confusion with the weight $w$ in Subsection 5.2, we denote this weight function by $v$.

If a convex function $\Phi: [0, \infty) \to [0, \infty)$ satisfies the conditions $\Phi(x) = 0 \Leftrightarrow x = 0$ and $\lim_{x \to \infty} \Phi(x) = \infty$, then $\Phi$ is called a *Young function*. $\Phi$ is said to satisfy the $\Delta_2$*-condition* if there exists a real number $k > 0$ such that $\Phi(2x) \leq k\Phi(x)$ for every $x > 0$.

Given a weight function $v$ and a Young function $\Phi$, the Orlicz-Lorentz space is defined by

$$\Lambda^{v,\Phi}(X) = \{\varphi: X \to C: \varphi \text{ is measurable and } \int_0^{\mu(X)} \Phi(\alpha\varphi^*(t))v(t)dt < \infty \text{ for some } \alpha > 0\}$$

endowed with the *Luxemburg norm*

$$\|\varphi\|_{v,\Phi} = inf\{k > 0: \int_0^{\mu(X)} \Phi\left(\frac{|\varphi^*(t)|}{k}\right) v(t)dt \leq 1\}.$$

Then $\Lambda^{v,\Phi}$ is a Banach space. Moreover, if $\Phi$ satisfies the $\Delta_2$-condition, then the set of simple functions with finite measure support is dense in $\Lambda^{v,\Phi}$ [24].

If $v \equiv 1$, then $\Lambda^{v,\Phi}$ is called the *Orlicz space* $L^{\Phi}$ and if $\Phi(t) = t$, then $\Lambda^{v,\Phi}$ is the *Lorentz space* $\Lambda^v$.

In the case where $v \equiv 1$ and $\Phi(t) = t^p$, $\Lambda^{v,\Phi}$ is equal to the Lebesgue space $L^p(1 \leq p < \infty)$.

## 3. TRANSITIVITY, HYPERCYCLICITY AND RECURRENCE VIA FURSTENBERG FAMILIES FOR COMPOSITION OPERATORS

In this section, we characterize the $\mathcal{F}-$transitivity and investigate the relation between $\mathcal{F}-$ versions of various dynamical properties for composition operators where $\mathcal{F}$ is a Furstenberg family.

Before proceeding to the main results of the section, we briefly introduce the setting we will focus on.

The natural framework for studying the dynamics of composition operators was first presented in [5]. Let $(X,\mathcal{B},\mu)$ be a $\sigma$-finite measure space and $(\mathcal{X},\|\cdot\|) \subset L^0_\mu(X)$ be a Banach space of measurable functions defined on $X$. F. Bayart *et al* [5] proposed the following four conditions (H1)-(H4) on the function space $\mathcal{X}$, which are easily checked to be satisfied in the case of the Lebesgue space $L^p(1 \leq p < \infty)$.

(H1) For any $A \in \mathcal{B}$ with finite measure, the function $\chi_A$ belongs to $\mathcal{X}$;

(H2) The set of simple functions which vanish outside a set of finite measure is dense in $\mathcal{X}$;

(H3) For all $\varepsilon > 0$, there exists $\delta > 0$ such that, for all $\psi \in \mathcal{X}$, for all $S \in \mathcal{B}$, $|\psi| \geq 1$ on $S$ and $\|\psi\| \leq \delta$ imply $\mu(S) < \varepsilon/2$;

(H4) For all $\eta > 0$ and for all $M > 0$, there exists $\varepsilon > 0$ such that for all $\psi \in \mathcal{X}$, for all $S \in \mathcal{B}$, $\mu(S) < \varepsilon$, $\psi = 0$ on $X\backslash S$ and $|\psi| \leq 2M$ imply $\|\psi\| < \eta/2$.

In [20], D. Gomes and K. -G. Grosse-Erdmann replaced the last two conditions with the following "apparently weaker" conditions (C1) and (C2) and proved that (H3) is equivalent to (C1), while (H4) implies (C2). However, as mentioned in [8], if $\mathcal{X}$ is a lattice (i.e. if $\varphi$, $\psi$ are measurable functions with $|\varphi| \leq |\psi|$ and $\psi \in \mathcal{X}$, then $\varphi \in \mathcal{X}$ and $\|\varphi\| \leq \|\psi\|$), then condition (C2) is in fact equivalent to (H4).

(C1) The inclusion map $I: \mathcal{X} \to L^0_\mu(X)$ is continuous;

(C2) For every set $A \in \mathcal{B}$ of finite measure, the map

$$J_A: \mathcal{B}(\mathcal{A}) \to \mathcal{X}, \mathcal{C} \mapsto \chi_C$$

is continuous.

In above conditions, $d(\varphi, \psi) = \inf_{\eta > 0}(\mu(\{x \in X: |\varphi(x) - \psi(x)| \geq \eta\}) + \eta)$ defines the metric in $L^0_\mu(X)$ and induces the convergence in measure, where $\mathcal{B}(A) := \{B \cap A: B \in \mathcal{B}\}$ is endowed with the pseudo-metric given by symmetric difference, that is, $d_A(E, F) = \mu(E \Delta F)$ for $E, F \in \mathcal{B}(A)$.

All the aforementioned conditions on $\mathcal{X}$ has emerged from the effort to enlarge the class of function spaces at our disposal. Indeed, not only Lebesgue spaces, but also their some well-known generalizations such as Orlicz spaces (see [8], Example 2.3) and Lorentz spaces (which we will show later in Subsection 5.1) come into the framework mentioned above.

In the sequel, we will assume that $f: X \to X$ is measurable and *nonsingular* (that is, $\mu(B) = 0$ implies $\mu(f^{-1}(B)) = 0$), which guarantees that $T_f: \varphi \mapsto \varphi \circ f$ is well-defined on $L^0_\mu(X)$. Then we call $(X, \mathcal{B}, \mu, f)$ a *measurable system*. If $f$ is bijective and $f^{-1}$ is also measurable and non-singular, then $(X, \mathcal{B}, \mu, f)$ is called an *invertible measurable system*. We say that $f^{-1}(\mathcal{B})$ is *essentially all of* $\mathcal{B}$ and denote it by $f^{-1}(\mathcal{B}) =_{\text{ess}} \mathcal{B}$ if for any $A \in \mathcal{B}$ there exists $B \in \mathcal{B}$ with $\mu(A \Delta f^{-1}(B)) = 0$.

Also, we always suppose that $T_f$ is bounded on $\mathcal{X}$ and $\mathcal{F}$ is a Furstenberg family.

Now we are ready to give the main results of this section. In order to characterize the $\mathcal{F}-$transitivity for composition operators, we consider the following $\mathcal{F}-$*Transitive Runaway Condition* on $f$. Recall that the outer measure of $A \subset X$ is given by $\mu^*(A) = \inf\{\mu(B): A \subset B, B \in \mathcal{B}\}$.

($\mathcal{F}-$TRC) For any $\varepsilon > 0$ and $A \in \mathcal{B}$ with finite measure, there exist $F \in \mathcal{F}$ denoted by a strictly increasing sequence $(n_k)_{k=1}^{\infty}$ and a sequence $\{B_k\}_{k=1}^{\infty}$ of measurable sets of $X$ such that for every $k \in \mathbb{N}$,

$$\mu(A \backslash B_k) < \varepsilon, \quad \mu(f^{-n_k}(B_k)) < \varepsilon \quad \text{and} \quad \mu^*(f^{n_k}(B_k)) < \varepsilon.$$

By adopting similar arguments to the proof of Theorem 2.7 [20], we can prove the following proposition.

**Proposition 3.1.** *Let $\mathcal{X}$ satisfy the conditions (H1) and (C1). If $T_f$ is $\mathcal{F}$-transitive, then $f^{-1}(\mathcal{B}) =_{\text{ess}} \mathcal{B}$ and $f$ satisfies ($\mathcal{F}$-TRC).*

*Proof.* If $T_f$ is $\mathcal{F}$-transitive, then it is topologically transitive. So $T_f$ has a dense range and we obtain $f^{-1}(\mathcal{B}) =_{\text{ess}} \mathcal{B}$ by Lemma 2.6(a) [20].

Now let us show that $f$ satisfies ($\mathcal{F}-$TRC). Let $A \in \mathcal{B}$ be a set of finite measure and $\varepsilon > 0$. By conditions (H1) and (C1) there exists $\delta > 0$ such that

$$\|\varphi - 2\chi_A\| < \delta \Rightarrow d(\varphi, 2\chi_A) < \frac{\varepsilon}{2} \quad \text{and} \quad \|\varphi - 4\chi_A\| < \delta \Rightarrow d(\varphi, 4\chi_A) < \frac{\varepsilon}{2}.$$

Since $T_f$ is $\mathcal{F}-$ transitive, we have $N(B(2\chi_A, \delta), B(4\chi_A, \delta)) \in \mathcal{F}$ where $B(2\chi_A, \delta)$ denotes the $\delta$-neighborhood of $2\chi_A$. If we denote $F$ by a strictly increasing sequence $(n_k)_{k=1}^{\infty}$, then there exists $\varphi_k \in \mathcal{X}$ such that $\|\varphi_k - 2\chi_A\| < \delta$ and $\|\varphi_k \circ f^{n_k} - 4\chi_A\| < \delta$ for every $k \in \mathbb{N}$. Now proceeding in exactly the same way as in the proof of Theorem 2.7 [20] yields the sequence $\{B_k\}_{k=1}^{\infty}$ of measurable sets satisfying ($\mathcal{F}$-TRC), which concludes the proof. □

**Remark 3.1.** *If we set $\mathcal{F} = \mathcal{F}_{\text{inf}}$ in above proposition, then we obtain Theorem 2.7 [20].*

**Proposition 3.2.** *Let $\mathcal{X}$ satisfy the conditions $(H2)$ and $(C2)$. If $f^{-1}(\mathcal{B}) =_{ess} \mathcal{B}$ and $f$ satisfies ($\mathcal{F}$-TRC), then $T_f$ is $\widetilde{\mathcal{F}}-$transitive on $\mathcal{X}$.*

*Proof.* If $f$ satisfies ($\mathcal{F}-$TRC), then it clearly satisfies (HRC) stated in [20], which imply that $T_f$ is weakly mixing by Theorem 2.9 [20]. Therefore, in view of Lemma 2.3 [9], it suffices to show that $T_f$ is $\mathcal{F}-$transitive.

Assume that $U$ and $V$ are nonempty open sets of $\mathcal{X}$. By condition (H2) there are simple functions $\varphi = \sum_{j \in J} a_j \chi_{A_j}, \psi = \sum_{j \in J} b_j \chi_{B_j} \in \mathcal{X}$ and $\eta > 0$ such that $B(\varphi, \eta) \subset U$ and $B(\psi, \eta) \subset V$. If we put $M = 1 + \sum_{j \in J} (|a_j| + |b_j|)$, then by condition (C2) and Lemma 2.4 [20], there exists $\varepsilon > 0$ such that for sets $E, F \in \mathcal{B}$ of finite measure,

$$\mu(E \Delta F) < \varepsilon \quad \Rightarrow \quad \|\chi_E - \chi_F\| < \frac{\eta}{2M}.$$

Now if we set $A = \bigcup_{j \in J} (A_j \cup B_j)$ and apply the condition ($\mathcal{F}$-TRC), then there exist $F \in \mathcal{F}$ denoted by a strictly increasing sequence $(n_k)_{k=1}^{\infty}$ and a sequence $\{B_k\}_{k=1}^{\infty}$ of measurable sets of $X$ such that for every $k \in \mathbb{N}$,

$$\mu(A \backslash B_k) < \varepsilon, \quad \mu(f^{-n_k}(B_k)) < \varepsilon \quad \text{and} \quad \mu^*(f^{n_k}(B_k)) < \varepsilon$$

hold. Again, similar discussion as in the proof of Theorem 2.9 [20] yields $F \subset N(U, V)$, which shows $N(U, V) \in \mathcal{F}$. □

**Remark 3.2.** *Proposition 3.2 coincides with Theorem 2.9 [20] where $\mathcal{F} = \mathcal{F}_{\text{inf}}$.*

Now by combining Proposition 3.1 and 3.2, we characterize the $\mathcal{F}-$transitivity for composition operators in our setting. Note that we do not assume that $\mathcal{X}$ is a lattice.

**Theorem 3.3.** *Let $\mathcal{X}$ satisfy the conditions (H1), (H2), (C1) and (C2). Then the following assertions are equivalent:*

*(1)* $T_f$ *is* $\mathcal{F}$*-transitive;*

*(2)* $T_f$ *is* $\widetilde{\mathcal{F}}$*-transitive;*

*(3)* $f^{-1}(\mathcal{B}) =_{\text{ess}} \mathcal{B}$ *and* $f$ *satisfies (*$\mathcal{F}$*-TRC).*

*Proof.* It is clear by Proposition 3.1 and 3.2.

**Remark 3.3** *If we set* $\mathcal{F} = \mathcal{F}_{\text{inf}}$ *and* $\mathcal{F} = \mathcal{F}_{\text{cof}}$*, then Theorem 3.3 coincides with Theorem 2.11 and Theorem 2.12 [20], respectively.*

Under stronger assumptions on the symbol $f$ and the underlying space, we can provide a simpler characterization of $\mathcal{F}-$transitivity for $T_f$. We omit the proof since it is an analogue of Corollary 1.3 [5].

**Corollary 3.4.** *Let* $(X,B,\mu,f)$ *be an invertible and finite measurable system and* $\mathcal{X}$ *satisfy the conditions (H1), (H2), (C1) and (C2). Then the following assertions are equivalent:*

*(1)* $T_f$ *is* $\mathcal{F}$*-transitive;*

*(2)* $T_f$ *is* $\widetilde{\mathcal{F}}$*-transitive;*

*(3) For every* $\varepsilon > 0$*, there exist a set* $F \in F$ *denoted by a strictly increasing sequence* $(n_k)_{k=1}^{\infty}$ *and a sequence* $\{B_k\}_{k=1}^{\infty}$ *of measurable sets of* $X$ *such that for every* $k \in N$*,*

$$\mu(X \backslash B_k) < \varepsilon \quad \textit{and} \quad B_k \cap f^{n_k}(B_k) = \emptyset$$

*hold.*

Now we focus on the particular case where the system is dissipative. The measurable system $(X,\mathcal{B},\mu,f)$ is called *dissipative* if there exists $W \in \mathcal{B}$ with the following properties:

(1) $f^m(W) \in \mathcal{B}$ for every $m \in \mathbb{Z}$;

(2) $f^m(W), m \in \mathbb{Z}$ are pairwise disjoint;

(3) $X = \bigcup_{m \in \mathbb{Z}} f^m(W)$.

In this case, $W$ is called the *wandering set* of the system. One of the most typical examples of dissipative measurable systems is a bilateral shift, that is, $X = \mathbb{Z}$, $f(i) = i + 1$ and $W = \{0\}$.

For dissipative systems, the following "localized" versions of conditions (H1), (H2), (C1) and (C2) were introduced and considered in [20]. Here we adopt the notation $W_m = f^m(W)$.

(LH1) For any $A \in \mathcal{B}(W_m), m \in \mathbb{Z}$ with finite measure, $\chi_A \in \mathcal{X}$;

(LH2) The set of simple functions of the form $\sum_{j=1}^{M} a_j \chi_{A_j}$ is dense in $\mathcal{X}$, where $\mu(A_j) < \infty$ and $A_j \in \mathcal{B}(W_m)$ for some $m \in \mathbb{Z}$;

(LC1) The family of maps

$$I_m : \mathcal{X} \to L_{\mu}^{0}(W_m); \varphi \mapsto \varphi|_{W_m}, \quad m \in Z$$

is equicontinuous;

(LC2) The family of maps

$$J_A: \mathcal{B}(\mathcal{A}) \to \mathcal{X}; \mathcal{C} \mapsto \chi_C,$$

where $A \in \mathcal{B}(W_m)$ for some $m \in \mathbb{Z}$ and of finite measure, is equicontinous.

**Remark 3.4.** *In [20] it was pointed out that the conditions (H1), (C1) and (C2) are stronger than their corresponding local versions, whereas (H2) and (C2) imply (LH2). Thus together, conditions (H1)-(C2) are stronger than (LH1)-(LC2). However, it is worth noting that in the case where the measure $\mu$ is finite, the following assertions are valid:*

*(1) If $\mathcal{X}$ is a lattice, then (H1) is equivalent to $\chi_X \in \mathcal{X}$;*

*(2) (C1) is satisfied if and only if (LC1) holds.*

*Proof.* (1) Since $\mu(X) < \infty$, condition (H1) implies $\chi_X \in \mathcal{X}$. If $\mathcal{X}$ is a lattice, then we have $\chi_A \in \mathcal{X}$ for any $A \in \mathcal{B}$ of finite measure as $|\chi_A| \leq |\chi_X|$ and $\chi_X \in \mathcal{X}$.

(2) We only need to show that (LC1)$\Rightarrow$(C1) holds. Let $\varepsilon > 0$ be arbitrary. Since $\mu(X) = \sum_{m \in \mathbb{Z}} \mu(W_m) < \infty$, there exists $N \in \mathbb{N}$ such that $\sum_{|m| \geq N} \mu(W_m) < \frac{\varepsilon}{4}$. By $(LC1)$ and Lemma 2.1 [20] we can find $\delta > 0$ such that $\|\varphi\| < \delta$ implies $\mu(\{x \in X: |\varphi|_{W_m}| \geq 1\}) < \frac{\varepsilon}{8N}$ for each $-N < m < N$. Hence we obtain

$$\begin{aligned} \mu(\{x \in X: |\varphi| \geq 1\}) &\leq \sum_{|m| \geq N} \mu(W_m) + \sum_{|m| < N} \mu(\{x \in W_m: |\varphi| \geq 1\}) \\ &< \frac{\varepsilon}{4} + 2N \cdot \frac{\varepsilon}{8N} = \frac{\varepsilon}{2} \end{aligned}$$

for every $\varphi \in \mathcal{X}$ with $\|\varphi\| < \delta$. This shows that condition (H3), or equivalently, (C1) is satisfied. □

One of the main results in [17] was, for invertible and dissipative measurable systems, $T_f$ is hypercyclic on $L^p$ if and only if it is recurrent. Extending this result, the authors of [20] proved that the same fact also holds true in the dissipative setting under weaker assumptions, that is, $f$ may not be invertible and $\mathcal{X}$ satisfies (LH1), (LH2), (LC1) and (LC2). Then a natural question arises. Are the $\mathcal{F}-$versions of recurrence and hypercyclicity still equivalent for dissipative dynamical systems? We seek an answer to this question in two directions, that is, by investigating the relation between $\mathcal{F}-$recurrence and $\mathcal{F}-$hypercyclicity and the one between topological $\mathcal{F}-$recurrence and $\mathcal{F}-$transitivity.

**Corollary 3.5.** *Let $(X,B,\mu,f)$ be a dissipative measurable system and $\mathcal{X}$ satisfy the conditions (LH1), (LH2), (LC1) and (LC2). If $T_f$ is $\mathcal{F}-$recurrent, then $T_f$ is $bF-$hypercyclic. In particular, assume that $\mathcal{F}$ is a block family, then $T_f$ is $\mathcal{F}-$recurrent if and only if it is $\mathcal{F}-$hypercyclic.*

*Proof.* Since $T_f$ is $\mathcal{F}-$recurrent it is recurrent, which implies that $T_f$ is hypercyclic by Theorem 4.6 [20]. Therefore Corollary 2.6 [12] shows that $T_f$ is $b\mathcal{F}-$hypercyclic on $\mathcal{X}$. If $\mathcal{F}$ is a block family, the conclusion follows from the fact $b\mathcal{F} = \mathcal{F}$. □

**Remark 3.5.** *Setting $\mathcal{F} = \mathcal{F}_{\mathrm{inf}}$, Corollary 3.5 yields Theorem 4.3 [20]. In addition, it also claims that $T_f$ is reiteratively recurrent ($\mathcal{AP}_{\mathrm{b}}-$recurrent) on $\mathcal{X}$ if and only if it is reiteratively hypercyclic($\mathcal{AP}_{\mathrm{b}}-$hypercyclic).*

The following theorem characterizes the topological $\mathcal{F}-$recurrence of composition operators in the dissipative setting and, at the same time, establishes its equivalence to $\mathcal{F}-$transitivity.

**Theorem 3.6.** *Let $(X,B,\mu,f)$ be a dissipative measurable system and $\mathcal{X}$ satisfy the conditions (LH1), (LH2), (LC1) and (LC2). If $\mathcal{F}$ is a right-invariant Furstenberg family, then the following assertions are equivalent:*

*(1) $T_f$ is topologically $\mathcal{F}-$recurrent;*

*(2) $T_f$ is $\mathcal{F}-$transitive;*

*(3) $f$ satisfies ($\mathcal{F}$-TRC).*

*Proof.* It suffices to verify (1)$\Rightarrow$(2). If $T_f$ is topologically $\mathcal{F}-$recurrent, then it is recurrent. By Theorem 4.6 [20] the latter implies that $T_f$ is topologically transitive. Now for nonempty open sets $U,V \subset \mathcal{X}$, we can find $n \in \mathbb{N}$ such that $W = U \cap T_f^{-n}V \neq \emptyset$. Since $T_f$ is topologically $\mathcal{F}-$recurrent, we obtain $F := N(W,W) \in \mathcal{F}$. By

$$F + n \subset N(W,T_f^n W) \subset N(U,V)$$

and right-invariance of $\mathcal{F}$, we conclude $N(U,V) \in \mathcal{F}$. □

## 4. DISJOINT DYNAMICS FOR COMPOSITION OPERATORS

Here we study disjoint dynamics of composition operators acting in the framework of [5] and [20], that is, the one mentioned at the beginning of the previous section.

Again, we suppose that $(X,\mathcal{B},\mu)$ is a $\sigma$-finite measure space and $(\mathcal{X},\|\cdot\|) \subset L_\mu^0(X)$ is a Banach space of measurable functions defined on $X$. We also assume that for $N$ given nonsingular and measurable functions $f_r: X \to X(r = 1,2,\ldots,N)$, each one of them induces a bounded composition operator $T_{f_r}: \varphi \mapsto \varphi \circ f_r$ on $\mathcal{X}$. Now, regarding the disjoint $\mathcal{F}-$transitivity for the $N-$tuple $(T_{f_1},\ldots,T_{f_N})$ of composition operators, we define the following *disjoint $\mathcal{F}-$Transitivity Runaway Condition* for $(f_1,\ldots,f_N)$:

($d-\mathcal{F}-$TRC) For every $\varepsilon > 0$ and $A \in \mathcal{B}$ of finite measure, there exist $F \in \mathcal{F}$ denoted by a strictly increasing sequence $(n_k)_{k=1}^{\infty}$ and sequences of measurable sets $\{B_k\}_{k=1}^{\infty}$, $\{C_{1,k}\}_{k=1}^{\infty}$, $\{C_{2,k}\}_{k=1}^{\infty}$, … , $\{C_{N,k}\}_{k=1}^{\infty}$ such that for each

$k \in \mathbb{N}$,

$$\mu(A \backslash B_k) < \varepsilon,$$

$$\mu(f_r^{-n_k}(B_k)) < \varepsilon, \quad f_r^{n_k}(B_k) \subset C_{r,k}, \quad \mu(C_{r,k}) < \varepsilon, \quad (r = 1,2,\ldots,N)$$

$$\mu(f_s^{-n_k}(C_{r,k})) < \varepsilon \quad (r,s = 1,2,\ldots,N, \quad r \neq s)$$

hold.

**Proposition 4.1.** *Let $\mathcal{X}$ satisfy the conditions (H1) and (C1). If $(T_{f_1},\ldots,T_{f_N})$ is disjoint $\mathcal{F}$-transitive on $\mathcal{X}$, then $f_r^{-1}(\mathcal{B}) =_{\text{ess}} \mathcal{B}$ for every $r = 1,2,\ldots,N$ and $(f_1,\ldots,f_N)$ satisfies ($d - F -$TRC).*

*Proof.* Since $(T_{f_1},\ldots,T_{f_N})$ is disjoint $\mathcal{F}-$ transitive, each $T_{f_r}(r = 1,\ldots,N)$ is $\mathcal{F}-$transitive, which yields $f_r^{-1}(\mathcal{B}) =_{ess} \mathcal{B}$ by Lemma 2.6(a) [20]. Now let $A \in \mathcal{B}$ be a set of finite measure and $\varepsilon > 0$ be arbitrary. By condition $(C1)$, we can find $\delta > 0$ such that $\|\varphi - 2n\chi_A\| < \delta$ implies $d(\varphi, 2n\chi_A) < \frac{\varepsilon}{2N}$ for every $1 \leq n \leq N + 1$. If we set $U = B(2\chi_A, \delta)$ and $V_r = B((2r + 2)\chi_A, \delta)$, then we have $F = N(U, V_1, \ldots, V_N) \in \mathcal{F}$ by hypothesis. Denoting the set $F$ by a strictly increasing sequence $(n_k)_{k=1}^{\infty}$, we deduce that there exists $\varphi_k \in U$ with $T_{f_r}^{n_k} \varphi_k \in V_r$ for every $1 \leq r \leq N$. Now fix $k \in \mathbb{N}$ and $r \in \{1,\ldots,N\}$. We set

$$D_k := \{x \in X : |\varphi_k(x) - 2| < 1\}, \quad C_{r,k} := \{x \in X : |\varphi_k(x) - (2r + 2)| < 1\}$$

and

$$B_k = D_k \cap f_1^{-n_k}(C_{1,k}) \cap f_2^{-n_k}(C_{2,k}) \cap \ldots \cap f_N^{-n_k}(C_{N,k}) \cap A.$$

We show that the sequences of measurable sets $\{B_k\}_{k=1}^{\infty}$, $\{C_{1,k}\}_{k=1}^{\infty}$, ..., $\{C_{N,k}\}_{k=1}^{\infty}$ satisfy the ($d - \mathcal{F} -$TRC). First we have

$$\|\varphi_k - 2\chi_A\| < \delta \Rightarrow d(\varphi_k, 2\chi_A) < \frac{\varepsilon}{2N} \Rightarrow \mu\{x \in X : |(\varphi_k - 2\chi_A)(x)| \geq 1\} < \frac{\varepsilon}{2N}$$

and

$$\mu\{x \in X : |(\varphi_k \circ f_r^{n_k} - (2r + 2)\chi_A)(x)| \geq 1\} < \frac{\varepsilon}{2N}.$$

in the similar way. On the other hand, one can check

$$A \backslash D_k = \{x \in A : |\varphi_k(x) - 2| \geq 1\} \subset \{x \in X : |(\varphi_k - 2\chi_A)(x)| \geq 1\}$$

and

$$\begin{aligned} A \backslash f_r^{-n_k}(C_{r,k}) &= \{x \in A : |\varphi_k \circ f_r^{n_k}(x) - (2r + 2)| \geq 1\} \\ &\subset \{x \in X : |(\varphi_k \circ f_r^{n_k} - (2r + 2)\chi_A)(x)| \geq 1\}, \end{aligned}$$

by which we obtain

$$\mu(A \backslash D_k) < \frac{\varepsilon}{2N} \quad \text{and} \quad \mu(A \backslash f_r^{-n_k}(C_{r,k})) < \frac{\varepsilon}{2N}.$$

Therefore we have $\mu(A \backslash B_k) < \varepsilon$.

Next, since

$$\begin{aligned} f_r^{-n_k}(D_k) &= \{x \in X : |\varphi_k \circ f_r^{n_k}(x) - 2| < 1\} \\ &\subset \{x \in X : |(\varphi_k \circ f_r^{n_k} - (2r + 2)\chi_A)(x)| \geq 1\}, \end{aligned}$$

we obtain $\mu(f_r^{-n_k}(B_k)) \leq \mu(f_r^{-n_k}(D_k)) < \frac{\varepsilon}{2N} < \varepsilon$.

Also we have $\mu(C_{r,k}) \leq \mu\{x \in X : |(\varphi_k - 2\chi_A)(x)| \geq 1\} < \varepsilon$.

Now it remains to show that $\mu(f_s^{-n_k}(C_{r,k})) < \varepsilon$ holds for every $s \neq r$. By

$$\begin{aligned} f_s^{-n_k}(C_{r,k}) &= \{x \in X : |\varphi_k \circ f_s^{n_k}(x) - (2r + 2)| < 1\} \\ &\subset \{x \in X : |(\varphi_k \circ f_s^{n_k} - (2s + 2)\chi_A)(x)| \geq 1\} \end{aligned}$$

we deduce that $\mu(f_s^{-n_k}(C_{r,k})) < \varepsilon$, which concludes the proof. □

**Proposition 4.2.** *Let $\mathcal{X}$ satisfy the conditions $(H2)$ and $(C2)$. If $f_r^{-1}(\mathcal{B}) =_{\text{ess}} \mathcal{B}$ for every $r = 1,2,\ldots,N$ and $(f_1,\ldots,f_N)$ satisfies ( $d - F - TRC$), then $(T_{f_1},\ldots,T_{f_N})$ is disjoint $\mathcal{F}$-transitive on $\mathcal{X}$.*

*Proof.* Let $U,V_1,\ldots,V_N$ be nonempty open subsets of $\mathcal{X}$. Our aim is to show $N(U,V_1,\ldots,V_N) \in \mathcal{F}$. By (H2) there are simple functions $\varphi = \sum_{j \in J} a^{(j)} \chi_{P^{(j)}} \in U, \psi_r = \sum_{j \in J} b_r^{(j)} \chi_{Q_r^{(j)}} \in V_r$ and $\eta > 0$ such that $B(\varphi,\eta) \subset U$ and $B(\psi_r,\eta) \subset V_r$ for each $r = 1,2,\ldots,N$. Let $M := \max_{j \in J}\{|a^{(j)}|,|b_1^{(j)}|,\cdots,|b_N^{(j)}|\}$ and $A = \bigcup_{j \in J} (P^{(j)} \cup \bigcup_r Q_r^{(j)})$. Since (C2) holds, by Lemma 2.4 [20], there exists $\varepsilon > 0$ such that

$$\mu(E \Delta F) < N\varepsilon \Rightarrow \|\chi_E - \chi_F\| < \frac{\eta}{4MN|J|}$$

holds whenever $E,F \in \mathcal{B}$ are sets of finite measure.

Now let a strictly increasing sequence $F = (n_k)_{k=1}^{\infty} \in \mathcal{F}$ and sequences $\{B_k\}_{k=1}^{\infty},\{C_{1,k}\}_{k=1}^{\infty}, \ldots,\{C_{N,k}\}_{k=1}^{\infty}$ of measurable sets be given by hypothesis for $A$ and $\varepsilon$. For every $k \in \mathbb{N}$, if we set

$$\alpha_k = \sum_{j \in J} a^{(j)} \chi_{P^{(j)} \cap B_k} \quad \text{and} \quad \beta_{r,k} = \sum_{j \in J} b_r^{(j)} \chi_{Q_r^{(j)} \cap B_k} (r = 1,2,\ldots,N),$$

then we have

$$\|\chi_{P^{(j)}} - \chi_{P^{(j)} \cap B_k}\| = \|\chi_{P^{(j)} \backslash B_k}\| < \frac{\eta}{4MN|J|}$$

by $\mu(P^{(j)} \backslash B_k) \leq \mu(A \backslash B_k) < \varepsilon$. Thus we have $\|\varphi - \alpha_k\| < \frac{\eta}{4N}$. By similar arguments one can also show $\|\psi_r - \beta_{r,k}\| < \frac{\eta}{4N}$ for each $r = 1,2,\ldots,N$.

On the other hand, since $f_r^{-1}(\mathcal{B}) =_{\text{ess}} \mathcal{B}$ there exists $D_{r,k}^{(j)} \in \mathcal{B}$ with

$$\mu(f_r^{-n_k}(D_{r,k}^{(j)}) \Delta (Q_r^{(j)} \cap B_k)) = 0.$$

Now we set $E_{r,k}^{(j)} = D_{r,k}^{(j)} \cap C_{r,k}$ and

$$\varphi_k = \sum_j a^{(j)} \chi_{(P^{(j)} \cap B_k) \backslash \cup_{r,j} E_{r,k}^{(j)}} + \sum_j b_1^{(j)} \chi_{E_{1,k}^{(j)}} + \sum_j b_2^{(j)} \chi_{E_{2,k}^{(j)}} + \cdots + \sum_j b_N^{(j)} \chi_{E_{N,k}^{(j)}}.$$

We will prove that $\varphi_k \in U$ and $T_{f_r}^{n_k} \varphi_k \in V_r$ for every $r = 1,2,\ldots,N$, and hence,

$n_k \in N(U,V_1, \ldots,V_N)$. In fact, by observing

$$\mu((P^{(j)} \cap B_k)\Delta((P^{(j)} \cap B_k)\backslash \bigcup_{r,j} E_{r,k}^{(j)})) \le \mu(\bigcup_{r,j} E_{r,k}^{(j)}) \le \mu(\bigcup_{r} C_{r,k}) < N\varepsilon$$

and

$$\mu(E_{r,k}^{(j)}) \le \mu(C_{r,k}) < \varepsilon$$

we have $\|\alpha_k - \varphi_k\| < M|J| \cdot \frac{\eta}{4MN|J|} + MN|J| \cdot \frac{\eta}{4MN|J|} < \frac{\eta}{2}$ , which in turn yields $\|\varphi - \varphi_k\| \le \|\varphi - \alpha_k\| + \|\alpha_k - \varphi_k\| < \eta$ by triangle inequality.

It remains to verify $\varphi_k \circ f_r^{n_k} \in V_r$. Clearly we have

$$\begin{aligned} &\varphi_k \circ f_r^{n_k} = \\ &= \sum_{j} a^{(j)} \chi_{f_r^{-n_k}((P^{(j)} \cap B_k)\backslash \cup_{r,j} E_{r,k}^{(j)})} + \sum_{j} b_1^{(j)} \chi_{f_r^{-n_k}(E_{1,k}^{(j)})} + \cdots + \sum_{j} b_N^{(j)} \chi_{f_r^{-n_k}(E_{N,k}^{(j)})}. \end{aligned}$$

Now we evaluate the norm of each term. By

$$\mu(f_r^{-n_k}((P^{(j)} \cap B_k)\backslash \cup_{r,j} E_{r,k}^{(j)})) \le \mu(f_r^{-n_k}(B_k)) < \varepsilon,$$

the norm of the first term does not exceed $M|J| \cdot \frac{\eta}{4MN|J|} = \frac{\eta}{4N}$. Also for $s \ne r$, we obtain

$$\mu(f_r^{-n_k}(E_{s,k}^{(j)})) \le \mu(f_r^{-n_k}(C_{s,k})) < \varepsilon \Rightarrow \| \sum_{j} b_s^{(j)} \chi_{f_r^{-n_k}(E_{s,k}^{(j)})} \| < \frac{\eta}{4N}.$$

Finally, by definitions of $D_{r,k}^{(j)}$ and $E_{r,k}^{(j)}$ we have

$$\mu(f_r^{-n_k}(E_{r,k}^{(j)})\Delta(Q_r^{(j)} \cap B_k)) \le \mu(f_r^{-n_k}(D_{r,k}^{(j)})\Delta(Q_r^{(j)} \cap B_k)) = 0$$

and therefore, combining the above estimates, we deduce $\|\beta_{r,k} - \varphi_k \circ f_r^{n_k}\| < \frac{\eta}{2}$. Applying triangle inequality yields $T_{f_r}^{n_k}\varphi_k \in V_r$ for every $r = 1,2,\ldots,N$ . Hence we have obtained $F \subset N(U,V_1,\ldots V_N)$ and this shows $N(U,V_1,\ldots V_N) \in \mathcal{F}$, which implies that $(T_{f_1},\ldots,T_{f_N})$ is disjoint $\mathcal{F}$ −transitive. □

Combining Proposition 4.1 and 4.2, we obtain the characterization of disjoint $\mathcal{F}$ −transitivity for composition operators.

**Theorem 4.3.** *Let $\mathcal{X}$ satisfy the conditions (H1), (H2), (C1) and (C2). Then $(T_{f_1},\ldots,T_{f_N})$ is disjoint $\mathcal{F}$-transitive on $\mathcal{X}$ if and only if $f_r^{-1}(\mathcal{B}) =_{ess} \mathcal{B}$ for every $r = 1,2,\ldots,N$ and $(f_1,\ldots,f_N)$ satisfies ($d - F -$TRC).*

The authors of [26] already mentioned that in the following chain of implications;

$$\begin{aligned} d - \text{Hypercyclicity Criterion} &\Rightarrow d - \text{weak mixing} \\ &\Rightarrow d - \text{topologically transitive} \Rightarrow d - \text{hypercyclic} \end{aligned}$$

none of the converses are valid. Indeed, Theorem 2.3 [28] shows that the converse of the first implication does not hold true in general, while [19] and Corollary 3.5 [28] show that the second and third converses are not true, respectively. However, C. Cobollo and A. Peris [14] observed that if the operators satisfy the so-called "commutativity assumption", i.e. $T_1$ commutes with other $T_i(i = 2,\ldots,N)$s, then $N-$tuple $(T_1,\ldots,T_N)$ is disjoint transitive if and only if it is disjoint hypercyclic.

Here we show that for composition operators satisfying the commutativity assumption, we can even claim something stronger: four properties mentioned above are *all equivalent*.

**Theorem 4.4.** *Let $\mathcal{X}$ satisfy the conditions (H1), (H2), (C1) and (C2). If $f_1$ commutes with each $f_2,\ldots,f_N$, then the following assertions are equivalent:*

*(1) $(T_{f_1},\ldots,T_{f_N})$ is disjoint hypercyclic on $\mathcal{X}$;*

*(2) $(T_{f_1},\ldots,T_{f_N})$ is disjoint transitive on $\mathcal{X}$;*

*(3) $(T_{f_1},\ldots,T_{f_N})$ is disjoint weakly mixing on $\mathcal{X}$;*

*(4) $(T_{f_1},\ldots,T_{f_N})$ satisfies the Disjoint Hypercyclicity Criterion;*

*(5) $f_r^{-1}(\mathcal{B}) =_{\text{ess}} \mathcal{B}$ for each $r = 1,2,\ldots,N$ and $(f_1,\ldots,f_N)$ satisfies ($d-\mathcal{F}_{\text{inf}}-$TRC).*

*Proof.* $(T_{f_1},\ldots,T_{f_N})$ satisfies the commutativity assumption since $f_1$ commutes with each $f_2$, ..., $f_N$. Thus we have (1)$\Rightarrow$(2) by Proposition 3.6 [14].

(4)$\Rightarrow$ (3) $\Rightarrow$ (2) $\Rightarrow$(1) is clear.

(2)$\Rightarrow$(4) Let $(T_{f_1},\ldots,T_{f_N})$ be disjoint transitive. Then each $T_{f_r}(r = 1,2,\ldots,N)$ is topologically transitive, and therefore weakly mixing by Theorem 3.3. Now by commutativity assumption and Proposition 3.8 [14], we deduce that $(T_{f_1},\ldots,T_{f_N})$ is disjoint weakly mixing of any order. This is equivalent to the fact that $(T_{f_1},\ldots,T_{f_N})$ satisfies the Disjoint Hypercyclicity Criterion by Theorem 2.7 [3].

We obtain (2)$\Leftrightarrow$(5) by Theorem 4.3. □

**Remark.** *We note that the commutativity assumption on $(f_1,\ldots,f_N)$ is a "possible" one. For instance, if $f_r(r = 1,2,\ldots,N)$s are translations on abelian groups, then this assumption is clearly satisfied. Indeed, we will use Theorem 4.4 to construct a tuple of invertible weighted pseudo-shifts on $l^p(\mathbb{Z})$ that satisfies the Disjoint Hypercyclicity Criterion, see Subsection 5.2.*

We end this section with a result on disjoint chaos for composition operators. For convenience, we only focus on $L^p$ spaces. Recall that $f$ is said to satisfy the Summability Condition (SC) [18] if for every $\varepsilon > 0$ and $B \in \mathcal{B}$ of finite measure, there exists a measurable set $B \subset A$ such that

$$\mu(A \backslash B) < \varepsilon \quad \text{and} \quad \sum_{n \in Z} \mu(f^n(B)) < \infty.$$

**Corollary 4.5.** *Let $\mathcal{X} = L^p(X)(1 \leq p < \infty)$. Assume that the following hold:*

*(1)* $f_r^{-1}(\mathcal{B}) =_{ess} \mathcal{B}$ *for each* $r = 1,2,\ldots,N$ *and* $(f_1,\ldots,f_N)$ *satisfies* $(d - \mathcal{F}_{\inf} - TRC)$*;*

*(2) Each* $f_r(r = 1,2,\ldots,N)$ *satisfies the condition (SC).*

*Then* $(T_{f_1},\ldots,T_{f_N})$ *is disjoint chaotic. Moreover, if we further assume that every* $f_r(r = 1,2,\ldots,N)$ *is dissipative, then the converse is also true, that is,* $(T_{f_1},\ldots,T_{f_N})$ *is disjoint chaotic if and only if conditions (1) and (2) are both satisfied.*

*Proof.* By Remark 1.4 [16], $(T_{f_1},\ldots,T_{f_N})$ is disjoint chaotic if and only if $(T_{f_1},\ldots,T_{f_N})$ is disjoint transitive and each $T_{f_r}(r = 1,2,\ldots,N)$ is chaotic. We see that the former is equivalent to (1) by Theorem 4.3, while the latter is verified by Theorem 3.2 [18] together with (2).

If $f_r(r = 1,2,\ldots,N)$s are all dissipative, then chaos for each $T_{f_r}$ is equivalent to satisfying condition (SC) by Corollary 3.5 [18]. This concludes the proof. □

# 5. APPLICATIONS

## 5.1. Composition operators on Orlicz-Lorentz spaces

In this subsection, we apply the results obtained in Section 3 and 4 to concrete function spaces, namely, Orlicz-Lorentz spaces. As already mentioned, the reason why we introduce rather "abstract" conditions like (H1), (H2), (C1) and (C2) is to add more generality to the function space we work in. In Example 2.3 [8] the authors pointed out that the Orlicz space, which is a natural generalization of the Lebesgue space, satisfies the conditions (C1) and (C2). Here we show that the Lorentz space, or more generally, Orlicz-Lorentz space also satisfies the conditions stated at the beginning of Section 3. This illustrates that our framework works in far more general contexts than Lebesgue spaces.

As we mentioned in Subsection 2.2, we assume that $(X,\mathcal{B},\mu)$ is a $\sigma$-finite measure space, $\Phi$ is a Young function that satisfies the $\Delta_2$-condition and $v: I \rightarrow (0,\infty)$ is a weight function (i.e. a non-increasing and locally integrable function with respect to Lebesgue measure) where $I = [0,\mu(X)]$ if $\mu(X) < \infty$ and $I = [0,\infty)$ if $\mu(X) = \infty$. Now we define

$$\nu(A) := \int_0^{\mu(A)} v(t)dt \quad (A \in B). \tag{1}$$

for $A \in \mathcal{B}$. Then one can easily check

$$\begin{aligned}
\|\chi_A\|_{v,\Phi} &= \inf\left\{k > 0: \int_0^{\mu(X)} \Phi\left(\frac{\chi_A^*(t)}{k}\right) v(t)dt \leq 1\right\} \\
&= \inf\left\{k > 0: \int_0^{\mu(A)} \Phi\left(\frac{1}{k}\right) v(t)dt \leq 1\right\} \\
&= \frac{1}{\Phi^{-1}\left(\frac{1}{\nu(A)}\right).}
\end{aligned} \tag{2}$$

First we recall the following results on boundedness of $T_f$ on $\Lambda^{v,\Phi}$.

**Theorem 5.1.** (Theorem 2.1 [23]) *If there exists $M > 0$ such that*

$$\mu(f^{-1}(A)) \leq M\mu(A)$$

*for every $A \in B$, then $T_f$ is bounded on $\Lambda^{v,\Phi}$. Conversely, if $T_f$ is bounded on $\Lambda^{v,\Phi}$, then there exists $N > 0$ such that*

$$\nu(f^{-1}(B)) \leq N\nu(B)$$

*for every $B \in B$.*

Now we show that the Orlicz-Lorentz space comes into the framework of Section 3 and 4.

**Proposition 5.2.** *Let $v$ be a weight function on $X$ and $\Phi$ be a Young function that satisfies the $\Delta_2$-condition. Then $\Lambda^{v,\Phi}$ satisfies the conditions (H1), (H2), (C1) and (C2).*

*Proof.* One can easily check $0 < \nu(A) < \infty$ for every $A \in \mathcal{B}$ with $0 < \mu(A) < \infty$. This implies $\|\chi_A\|_{v,\Phi} < \infty$ by (2) and therefore $\chi_A \in \Lambda^{v,\Phi}(X)$. In Subsection 2.2, we already mentioned that the condition (H2) is satisfied if $\Phi$ satisfies the $\Delta_2$-condition.

Now it remains to show that conditions (C1) and (C2) hold. To this end, one should observe

$$\|\chi_A\|_{v,\Phi} \to 0 \Leftrightarrow \Phi^{-1}(\frac{1}{\nu(A)}) \to \infty \Leftrightarrow \nu(A) \to 0 \Leftrightarrow \mu(A) \to 0$$

where the last equivalence is implied by $\lim_{r \to 0+} \int_0^r v(t)dt = 0$. □

**Remark.** *In [8] the stronger forms of conditions (C1) and (C2) were introduced:*

*(C1’) $\mu(|f| \geq 1)\mu(|g| \geq 1) \to 0$ as $\|f\|\|g\| \to 0$;*

*(C2’) $\|\chi_A\|\|\chi_B\| \to 0$ as $\mu(A)\mu(B) \to 0$.*

*These conditions served as a general setting to study supercyclic composition operators(see Corollary 2.14 [8]). By Remark 2.2 [8], if $\mu(X) < \infty$ then $\Lambda^{v,\Phi}$ satisfies the conditions (C1’) and (C2’), and hence the supercyclicity characterization in [8] can be applied.*

*However, in the general case, we can show that there exist Lorentz spaces that do not satisfy these stronger assumptions. Let $X = R$, $\Phi(t) = t$ and*

$$v(t) = \begin{cases} 1, & \textit{if } 0 \leq t \leq 1 \\ \dfrac{1}{2}t^{-\frac{1}{2}}, & \textit{if } t > 1 \end{cases},$$

*which is a weight function on $[0,\infty)$. Now for every $n \in N$, we take $A_n, B_n \in \mathcal{B}$ such that $\mu(A_n) = \frac{1}{n}$ and $\mu(B_n) = n$. Then we obtain*

$$\|\chi_{A_n}\|_{v,\Phi}\|\chi_{B_n}\|_{v,\Phi} = \nu(A_n)\nu(B_n) = \int_0^{\frac{1}{n}} v(t)dt \int_0^n v(t)dt = n^{-\frac{1}{2}} \to 0(n \to \infty)$$

*while $\mu(A_n)\mu(B_n) = 1$ for each $n \in N$. Therefore condition (C1’) is not satisfied for*

*Lorentz space* $\Lambda^{v}(X)$.

Now in view of Proposition 5.2, we can apply all the results obtained in Section 3 and 4 to composition operators on Orlicz-Lorentz spaces. In order to avoid redundancy, we only state the characterizations of $\mathcal{F}-$transitivity and disjoint $\mathcal{F}-$transitivity.

**Corollary 5.3.** *Let* $\mathcal{X} = \Lambda^{v,\Phi}(X)$. *The following assertions are equivalent:*

*(1)* $T_f$ *is* $\mathcal{F}-$*transitive;*

*(2)* $T_f$ *is* $\widetilde{\mathcal{F}}-$*transitive;*

*(3)* $f^{-1}(\mathcal{B}) =_{\text{ess}} \mathcal{B}$ *and* $f$ *satisfies (*$\mathcal{F}$*-TRC).*

**Corollary 5.4.** *Let* $\mathcal{X} = \Lambda^{v,\Phi}(X)$. *Then* $(T_{f_1},\ldots,T_{f_N})$ *is disjoint* $\mathcal{F}$*-transitive on* $\mathcal{X}$ *if and only if* $f_r^{-1}(\mathcal{B}) =_{\text{ess}} \mathcal{B}$ *for every* $r = 1,2,\ldots,N$ *and* $(f_1,\ldots,f_N)$ *satisfies* $(d - F -$*TRC).*

We end this subsection with an application to weighted shifts. In the special cases where $X = \mathbb{N}$ or $\mathbb{Z}$, Theorem 3.3 reproduces the characterization of $\mathcal{F}-$transitive weighted shifts given in Proposition 3.1 [9].

**Corollary 5.5.** *Let* $p \in [1,\infty)$, $X = N$ *or* $X = Z$, $\{v_i\}_{i \in X}$ *be a sequence of positive real numbers such that* $\sup_{i \in X} \frac{v_i}{v_{i+1}} < \infty$ *and* $f: X \to X$ *be defined by* $f(i) = i + 1$. *Then the following hold:*

*(1) In the case where* $X = N$, $T_f$ *is* $\mathcal{F}-$*transitive on* $l^p(\mathbb{N}, \mathbb{v})$ *if and only if*

$$\forall n \in N, \quad F - \lim_{i} v_{n+i} = 0.$$

*(2) In the case where* $X = Z$, $T_f$ *is* $\mathcal{F}-$*transitive on* $l^p(\mathbb{Z}, \mathbb{v})$ *if and only if*

$$\forall n \in Z, \quad F - \lim_{i} (v_{n+i}, v_{n-i}) = (0,0).$$

## 5.2. Invertible weighted pseudo-shifts on $l^p(\mathbb{Z})$ satisfying the Disjoint Hypercyclicity Criterion

Here we give an application of Theorem 4.4. In [10] it was proved that any tuple of bilateral weighted shifts, one of which is invertible, cannot be disjoint hypercyclic. In contrast, S. Ri and the second author [27] showed that there is a disjoint hypercyclic tuple of weighted pseudo-shifts on $l^p(\mathbb{Z})$ such that each one of them is invertible and the tuple of the inverses is also disjoint hypercyclic. In this subsection we use Theorem 4.4 to enhance this result further, that is, we construct a tuple of invertible weighted pseudo-shifts on $l^p(\mathbb{Z})$ which satisfies the Disjoint Hypercyclicity Criterion such that the tuple of inverses also satisfies the Disjoint Hypercyclicity Criterion.

To this end, we first need the following lemma, which provides the link between weighted pseudo-shifts on $l^p(\mathbb{Z})$ and (unweighted) composition operators on the weighted space $l^p(\mathbb{Z}, v)$.

**Lemma 5.6.** *Let* $p \in [1,\infty)$, $X = N$ *or* $X = Z$, $v = (v_i)_{i \in X}$ *be a sequence of positive real numbers and* $f: X \to X$ *be a strictly increasing function such that* $T_f: (x_i)_{i \in X} \mapsto (x_{f(i)})_{i \in X}$ *is bounded on* $l^p(X,v)$. *Then* $T_f$ *on* $l^p(X,v)$ *is isomorphic to a weighted pseudo-shift* $B_{w,f}$ *on* $l^p(X)$ *where the weight sequence* $w = (w_i)_{i \in X}$ *is given by* $w_i = (\frac{v_i}{v_{f(i)}})^{\frac{1}{p}}$.

*Proof.* We show that the mapping

$$D: (x_i)_{i \in X} \mapsto (v_i^{\frac{1}{p}} x_i)_{i \in X}$$

is an isomorphism between $l^p(X,v)$ and $l^p(X)$. One can easily check that $D: l^p(X,v) \to l^p(X)$ is a bijection. On the other hand, by

$$\|D((x_i)_{i \in X})\|_{l^p(X)}^p = \|(v_i^{\frac{1}{p}} x_i)_{i \in X}\|_{l^p(X)}^p = \sum_{i \in X} v_i |x_i|^p = \|(x_i)_{i \in X}\|_{l^p(X,v)}^p$$

we see that $D$ preserves norm, which implies both $D$ and $D^{-1}$ are continuous.

Now it remains to show $D \circ T_f = B_{w,f} \circ D$. In fact, this is easily verified by

$$(D \circ T_f)((x_i)_i) = D((x_{f(i)})_i) = (v_i^{\frac{1}{p}} x_{f(i)})_i$$

and

$$(B_{w,f} \circ D)((x_i)_i) = B_{w,f}((v_i^{\frac{1}{p}} x_i)_i) = (w_i v_{f(i)}^{\frac{1}{p}} x_{f(i)})_i = (v_i^{\frac{1}{p}} x_{f(i)})_i.$$

Hence $T_f$ is isomorphic to the weighted pseudo-shift $B_{w,f}$ on $l^p(X)$ via $D$. □

By combining Theorem 4.4 and Lemma 5.6, we can construct a tuple of weighted pseudo-shifts on $l^p(\mathbb{Z})$ possessing the properties mentioned above, which improves Theorem 2.5 [27].

**Theorem 5.7.** *There exists an N-tuple of weighted pseudo-shifts* $B_{w^{(1)},f_1}, \ldots, B_{w^{(N)},f_N}$ *on* $l^p(\mathbb{Z})(\mathbb{1} \leq \mathbb{p} < \infty)$ *satisfying the following conditions:*

*(1) Each* $B_{w^{(r)},f_r}(r = 1,2,\ldots,N)$ *is invertible;*

*(2)* $B_{w^{(1)},f_1}, \ldots, B_{w^{(N)},f_N}$ *satisfy the Disjoint Hypercyclicity Criterion;*

*(3)* $B_{w^{(1)},f_1}^{-1}, \ldots, B_{w^{(N)},f_N}^{-1}$ *satisfy the Disjoint Hypercyclicity Criterion.*

*Proof.* If we define $f_r(i) = i + r$ and $v_i = 2^{-|i|}$ for every $i \in \mathbb{Z}$, then we can easily see that each $T_{f_r}$ and its inverse $T_{g_r}$ are all bounded on $l^p(\mathbb{Z},v)$ where $g_r(i) = i - r$, which shows that every $T_{f_r}$ is invertible. Since $\lim_{|i| \to \infty} v_i = 0$, Theorem 4.4 implies that $T_{f_1}, \ldots, T_{f_N}$ and $T_{g_1}, \ldots, T_{g_N}$ satisfy the Disjoint Hypercyclicity Criterion.

Now let $B_{w^{(r)},f_r}(r = 1,\ldots,N)$ be weighted pseudo-shifts on $l^p(\mathbb{Z})$ where

$$w_i^{(r)} = \frac{v_i}{v_{i+r}} = 2^{|i+r|-|i|}, \quad i \in Z.$$

Then applying Lemma 5.6 yields that $B_{w^{(r)},f_r}$ is isomorphic to $T_{f_r}$ on $l^p(\mathbb{Z},v)$, from which we conclude that the $N$-tuple $B_{w^{(1)},f_1},\ldots,B_{w^{(N)},f_N}$ satisfies all the conditions stated in the theorem. □